\documentclass[a4paper]{amsart}
\usepackage{latexsym}\usepackage{ifthen}\usepackage[leqno]{amsmath}
\usepackage{enumerate}\usepackage{calc}\usepackage{hyphenat}
\usepackage{anyfontsize}
\usepackage{moresize}
\usepackage{mathtools}
\usepackage{bbm}
\usepackage{amstext,amsbsy,amsopn,amsthm,amsgen, amsmath}
\usepackage{amsfonts,amscd,amsxtra,upref}
\usepackage{graphicx,varwidth}
\usepackage{wrapfig}
\usepackage[margin=1in,headheight=13.6pt]{geometry}
\usepackage{comment}
\usepackage{mathtools}
\usepackage{mathdots}
\usepackage{tikz}
\usepackage{pdflscape}

\usepackage{multirow,multicol, makecell, booktabs}
\usepackage{float}
\usepackage{array,amsmath}

\usepackage{afterpage}

\usepackage{expl3,xparse}

\usepackage{tabularx}
\usepackage{stackrel}
\usepackage{caption, float}
\usepackage{hhline}
\usepackage{dirtytalk}

\usepackage{pdfpages}

\usepackage{picture}

\usepackage{epstopdf}
\usepackage{dsfont}
\usepackage{hyperref}
\usepackage{mathrsfs}\usepackage{euscript}\usepackage{amssymb}
\swapnumbers
\theoremstyle{plain}

\usepackage[
backend=bibtex,
style=alphabetic,
natbib=true,
sortlocale=en_US,
url=true,
doi=true,
eprint=true,
]{biblatex}
\newtheorem{Thm}{Theorem}[section]

\newtheorem{Lem}[Thm]{Lemma}

\newtheorem{Cor}[Thm]{Corollary}

\theoremstyle{definition}

\theoremstyle{remark}

\numberwithin{equation}{section}

\usepackage{scalerel}
\usepackage{stackengine,wasysym}

\usepackage{lipsum}
\newcommand*\quot[2]{{^{\textstyle #1}\big/_{\textstyle #2}}}

\newcommand{\myData}[1][]{
\author[D.\ Burek]{Dominik Burek}
\address{D.\ Burek{}\\{}
Faculty of Mathematics and Computer Science\\{}Jagiellonian University,
\L{}ojasiewicza 6\\{}30-348 Krak\'{o}w\\{}Poland}
\email{dominik.burek@uj.edu.pl}
}

\newcommand{\SData}[1][]{
\author[S.\ Cynk]{S{\l}awomir Cynk}
\address{S.\ Cynk{}\\{}
Faculty of Mathematics and Computer Science\\{}Jagiellonian University,
\L{}ojasiewicza 6\\{}30-348 Krak\'{o}w\\{}Poland}
\email{slawomir.cynk@uj.edu.pl}
}

\newcommand{\myCurrentData}[1][]{
\address{Current address:
Leibniz Universit{\"a}t Hannover\\{}Fakult{\"a}t f{\"u}r Mathematik und Physik \\{} Welfengarten 1\\{}30167 Hannover}}

\newcommand{\ZZ}{\mathbb{Z}}
\newcommand{\CC}{\mathbb{C}}

\newcommand{\SL}{\operatorname{SL}}

\newcommand{\ord}{\operatorname{ord}}
\newcommand{\Fix}{\operatorname{Fix}}

\newcommand{\overbar}[1]{\mkern 1.5mu\overline{\mkern-1.5mu#1\mkern-1.5mu}\mkern 1.5mu}

\renewcommand{\bar}{\overbar}

\begin{document}

	\title{Counterexamples to the Dais--Henk--Ziegler Conjecture}
	\myData
	\SData

    \begin{abstract}
    For every $n\geq 4$ we construct an infinite family of $n$-dimensional quotients $\quot{\CC^{n}}{G}$ which are complete intersections of codimension two and admit no projective crepant resolution.
    \end{abstract}

	\thanks{Data sharing is not applicable to this article as no datasets were generated or analysed during the current study.}

	\maketitle


\section{Introduction}

In \cite[Conjecture~1.1]{DHZ} Dais, Henk and Ziegler conjectured that for any finite subgroup $G\subset \SL_{n}(\CC)$, $n\geq 2$, the quotient $\quot{\CC^{n}}{G}$ admits a projective crepant resolution provided it has a minimal complete intersection embedding in $\mathbb{A}^{k}$ for some $k>n$. They proved the conjecture for abelian groups \cite[Theorem~1.2]{DHZ}. In dimensions two and three projective crepant resolutions always exist \cite{BKR}.

We shall prove the following theorem.

\begin{Thm}\label{main}
Let $m_{1}, m_{2}\geq 2$ be integers, not both even. Consider the fourfold $X_{m_{1},m_{2}}\subset \mathbb{A}^{6}$ given by the equations
$$c^{2}=b_{1}b_{2}, \quad d^2=\left(b_1-a_1^{m_1}\right)\left(b_2-a_{2}^{m_2}\right).$$
Then $X_{m_1, m_2}$ is a quotient of $\CC^{4}$ by a subgroup of $\SL_{4}(\CC)$ of order $4m_{1}m_{2}$. It is a minimally embedded complete intersection and admits no projective crepant resolution.
\end{Thm}

The examples $X_{3,2}$ and $X_{3,3}$ appeared in \cite{Burek-Cynk}, where we classified finite subgroups $G\subset\SL_4(\ZZ)$ according to whether $\quot{\CC^4}{G}$ admits a projective crepant resolution.

As a corollary we obtain the following result.

\begin{Cor}\label{main2}
For every $n\geq 4$ there are infinitely many finite subgroups $G\subset \SL_{n}(\CC)$ for which $\quot{\CC^{n}}{G}$ is a counterexample to the Dais--Henk--Ziegler conjecture. Moreover, the germs of these quotients at the origin are pairwise analytically non-isomorphic.
\end{Cor}

\section{The quotient construction}

Let $V=V_{1}\oplus V_{2}\simeq \CC^{4},$ where $V_{i}=\CC^{2}$ with coordinates $x_{i},$ $y_{i}.$ Put $$h_{i}(x_{i}, y_{i})=\left(\zeta_{i}x_{i}, \zeta_{i}^{-1}y_{i}\right), \quad \sigma_{i}(x_{i}, y_{i})=(y_{i}, x_{i}),$$ where $\zeta_{i}=e^{\frac{\pi \sqrt{-1}}{m_{i}}}.$

Then the group $W_{i}=\langle h_{i}, \sigma_{i}\rangle$ has order $4m_{i}$ and its abelianization is $\left(\ZZ/2\ZZ\right)^{2}$, with the image of $h_{i}^{a}\sigma_{i}^{b}$ being $(\bar{a}, \bar{b})$. Now take $$G:=W_{1}\times_{\left(\ZZ/2\ZZ\right)^{2}} W_{2}=\left\{(g_{1},g_{2})\in W_{1}\times W_{2}\colon \bar{g}_{1}=\bar{g}_{2}\right\}.$$ Then $G\subset \SL(V)$ and $|G|=4m_{1}m_{2}.$ Also $G=D\rtimes \langle B\rangle,$ where $$D=\left\{(h_{1}^a, h_{2}^b)\colon a\equiv b\pmod{2}\right\}$$ and $B=(\sigma_{1}, \sigma_{2})$ acts by inversion.

Now let $H=\langle (h_{1}^2, 1), (1,h_{2}^2)\rangle$. On each plane the invariants of $\langle h_{i}^2 \rangle $ are generated by $x_{i}y_{i},$ $x_{i}^{m_{i}}$ and $y_{i}^{m_{i}}.$ Put $$a_{i}:=x_{i}y_{i},\;\; s_{i}=\frac{x_{i}^{m_{i}}+y_{i}^{m_{i}}}{2}, \quad t_{i}=\frac{x_{i}^{m_{i}}-y_{i}^{m_{i}}}{2}.$$ Then $\quot{V}{H}$ has equations $$s_{i}^2-t_{i}^2=a_{i}^{m_{i}}.$$

The group $\quot{G}{H}\simeq\left(\ZZ/2\ZZ\right)^{2}$ changes the common sign of $s_{1},s_{2}$ and independently that of $t_{1},t_{2}$. Putting $$b_{i}:=s_{i}^2,\;\; c:=s_{1}s_{2},\;\; d:=t_{1}t_{2}$$ we get $$\CC[V]^{G}\simeq \quot{\CC[a_{1}, a_{2}, b_{1}, b_{2}, c, d]}{\left(c^2-b_1b_2, d^2-\left(b_1-a_1^{m_1}\right)\left(b_2-a_{2}^{m_2}\right)\right)}.$$ Indeed, the squarefree monomials in $s_1,$ $s_2,$ $t_1,$ $t_2$ form a basis of $\CC[V]^{H}$ over $\CC[a_{1}, a_{2}, b_{1}, b_{2}]$ and precisely $1,c,d,cd$ among these monomials are invariant under the action of $\quot{G}{H}.$ Consequently $$X_{m_{1},m_{2}}\simeq \quot{V}{G}\simeq \quot{\CC^{4}}{G}.$$ The two equations are monic in $c$ and $d$, respectively, and have no linear terms. Hence $X_{m_{1},m_{2}}$ is a minimally embedded complete intersection.

\section{The exceptional divisors}

Let $X:=X_{m_{1},m_{2}}$ and assume that $\pi\colon Y\to X$ is a projective crepant resolution. By the McKay correspondence \cite{RAItoReid} the conjugacy classes of junior elements $g\in G$ correspond to the exceptional prime divisors $E_{g}$ of $\pi$. Let $r$ be the order of $g$ and choose coordinates $z_1,\ldots,z_4$ in which $g$ is diagonal with eigenvalues $e^{\frac{2\pi \sqrt{-1}\alpha_{j}}{r}}$, $0\leq \alpha_{j}<r$. For
$$0\ne f=\sum c_{k}z_{1}^{k_1}\cdot \ldots \cdot z_{4}^{k_4}\in \CC[V]^{G}$$
we have
$$\ord_{E_g}(f)=\frac{1}{r}\min_{c_k\neq 0} \sum_{j=1}^{4}\alpha_{j}k_{j}.$$

\begin{Lem} The only exceptional prime divisors of $\pi$ are
$$E_{1,k}:=E_{(h_{1}^{2k}, 1)}, \quad  E_{2,k}:=E_{(1,h_{2}^{2k})},\quad E_{s}:=E_{(h_{1}\sigma_{1}, h_{2}\sigma_{2})},\quad E_{t}:=E_{(\sigma_{1}, \sigma_{2})},$$ where $1\leq k\leq \lfloor m_{i}/2\rfloor$ for $E_{i,k}.$ The orders of vanishing of $a_i,s_i^2,t_i^2$ are given by
$$
 \begin{array}{c|ccc}
 &a_i&s_i^2&t_i^2\\ \hline
 E_{i,k}&1&2k&2k\\
 E_s&0&1&0\\
 E_t&0&0&1
 \end{array}
$$\end{Lem}

\begin{proof}
An element of $D$ is junior if and only if it acts nontrivially on
exactly one of the planes $V_1,$ $V_2$. Its conjugacy class consists of this element and its inverse.

Every element of $DB$ has eigenvalues $1,$ $1,$ $-1,$ $-1$. Since
$$u(vB)u^{-1}=u^2vB$$ for $u,v\in D$, the conjugacy classes in $DB$
are parametrized by $\quot{D}{D^2}$.

Since $m_1,$ $m_2$ are not both even, precisely two pairs in
$\{0,m_1\}\times\{0,m_2\}$ have entries of the same parity. Thus
$|D[2]|=2$ and $D^2=H$, as $D^2\subset H$ and $[D:H]=2$.

For $E_{i,k}$ the normalized weights on $V_i$ are
$\frac{k}{m_i},1-\frac{k}{m_i}$ and on the other plane both are zero.

The forms $s_i,$ $t_i$ vanish with multiplicity one on the fixed lines
$x_i=\zeta_i y_i$ and $x_i=y_i$ of $h_i\sigma_i$ and $\sigma_i$,
respectively. This gives the table.
\end{proof}

Put $U:=\{cd\ne0\}\subset X_{m_{1},m_{2}}$. Since $U$ is smooth, we can identify $U$ with $\pi^{-1}(U)$.

\begin{Lem}\label{restr}
There exists an affine open subset $Y_0$ of $Y$ containing $U$ such
that the prime divisors in $Y_0\setminus U$ are precisely the restrictions
of either the pair $E_s,E_t$ or the pair $E_{1,1},E_{2,1}$.
\end{Lem}

\begin{proof}
Taking norms from $V$ we get $|G|\textup{Cl}(X)=0$. Hence we
may choose a relatively ample $\mathbb Q$-divisor on $Y$ of the form
$$
 A=-\sum_{i,k}\lambda_{ik}E_{i,k}-\frac{1}{2}(\mu_{s} E_{s}+\mu_{t} E_{t}).
$$

For $N$ sufficiently divisible, the linear system $|NA|$ has no base
points. Its sections are invariant polynomials, since they are regular
on $X$ in codimension one. Taking a member avoiding the generic points of all
exceptional divisors, we obtain $\lambda_{ik},\mu_s,\mu_t\geq0$.

Now put $\lambda_i:=\lambda_{i1}$. Take $f$ such that
$$\textup{div}_Y(f)+NA\in|NA|$$ does not contain $E_{i,1}$.
Comparing the weights of the monomials in $f$ we get
$$
 N\lambda_{ik}\leq\ord_{E_{i,k}}(f)
 \leq k\ord_{E_{i,1}}(f)=Nk\lambda_i.
$$

The above inequalities hold for any such $A$. By openness of ampleness
we may assume that all the coefficients
$\lambda_{ik},$ $\mu_s,$ $\mu_t$ are positive and
$$
 \lambda_{ik}<k\lambda_i\quad(k>1),\quad
 \lambda:=\lambda_1+\lambda_2\ne\mu_s+\mu_t=:\mu .
$$

Put $\delta:=\min\{\lambda,\mu\}$ and take
$$
 f:=\prod_{i=1}^{2}s_i^{\frac{N\lambda_i\mu_s}{\delta}}t_i^{\frac{N\lambda_i\mu_t}{\delta}},
$$
where $N$ is sufficiently divisible so that $NA$ is integral and
all the exponents are even.

By the previous lemma the coefficients of
$\frac{1}{N}\textup{div}_Y(f)+A$ at $E_{i,k},$ $E_s,$ $E_t$ are respectively
$$
 k\lambda_{i}\frac{\mu}{\delta}-\lambda_{ik},\quad
 \frac{\mu_s}{2}\left(\frac{\lambda}{\delta}-1\right),\quad
 \frac{\mu_t}{2}\left(\frac{\lambda}{\delta}-1\right).
$$
All of them are nonnegative. For $\lambda<\mu$ only the coefficients
at $E_s,$ $E_t$ vanish. For $\lambda>\mu$ only those at $E_{1,1},$ $E_{2,1}$
vanish.
Since $f$ vanishes on $X$ precisely along $cd=0$, it suffices to take
$$
 Y_0:=Y\setminus\operatorname{Supp}\left(\operatorname{div}_Y(f)+NA\right).
$$
Since $NA$ is ample over the affine variety $X$, the set $Y_0$ is also affine.
\end{proof}

\section{Proofs of the main results}

Let $Y_0$ be as in Lemma~\ref{restr} and let $F_1,$ $F_2$ be the two
prime divisors in $Y_0\setminus U$. By normality
\begin{equation}\label{wzor}
 \CC[Y_0]=\left\{f\in\mathcal O(U)\colon
 \operatorname{ord}_{F_1}(f)\geq0,\
 \operatorname{ord}_{F_2}(f)\geq0\right\}.
\end{equation}
Thus any normal affine variety containing $U$ and having the same two boundary valuations is isomorphic to $Y_0$.

\begin{Lem}\label{dhz:reflections}
If $F_1=E_s$ and $F_2=E_t$, then $Y_0$ is isomorphic to the following
hypersurface
$$
 (v^2-w^2)S=a_2^{m_2}-w^2a_1^{m_1},\quad vw\neq 0.
$$
Consequently $Y_0$ is singular.
\end{Lem}

\begin{proof}
On $U$ put
$$
 S:=s_1^2,\quad T:=t_1^2,\quad
 v:=\frac{s_2}{s_1}=\frac{c}{S},\quad w:=\frac{t_2}{t_1}=\frac{d}{T}.
$$
Then $$S-T=a_1^{m_1}\quad \textup{and}\quad v^2S-w^2T=a_2^{m_2}.$$ By eliminating $T$
we get the equation of the hypersurface $Z$ in the statement.

Since $b_1=S$, $b_2=v^2S$, $c=vS$ and $d=wT$, we have
$U\simeq Z\setminus\{ST=0\}$.

The equation of $Z$ is linear in $S$ with relatively prime coefficients.
Moreover,
$$
 \textup{Sing}(Z)=\left\{S=a_1=a_2=0,\; v^2=w^2\right\}.
$$
Thus $Z$ is irreducible and normal.

Putting $S=0$ we get $$a_2^{m_2}=w^2a_1^{m_1}.$$ The corresponding
binomial is irreducible since $\gcd(2,m_1,m_2)=1$. Similarly the
divisor $T=0$ is irreducible. Both $v$ and $w$ have order zero along $E_s$. Take eigencoordinates
$u_i,$ $z_i$ of weights zero and one for $h_i\sigma_i$. The initial
forms of $a_i,s_i$ are nonzero multiples of $u_i^2,u_i^{m_i-1}z_i$,
respectively.

Hence $a_1,a_2,v$ have algebraically independent residues. Since
$\ord_{E_s}(S)=1$, the centre of this valuation on $Z$
is the generic point of $S=0$. Similarly $E_t$ gives the valuation
of $T=0$. By~\eqref{wzor} we get $Y_0\simeq Z$.
\end{proof}

\begin{Lem}\label{dhz:rotations}
If $F_1=E_{1,1}$ and $F_2=E_{2,1}$, then $Y_0$ has a singularity
of type $\frac{1}{2}(1,1,1,1)$.
\end{Lem}

\begin{proof}
In the function field of $\quot{V}{H}$ put
$$
 u_i:=s_i,\quad z_i:=\frac{a_i}{s_i},\quad w_i:=\frac{t_i}{s_i}.
$$
Since $s_i^2-t_i^2=a_i^{m_i}$, we get two smooth affine surfaces
$$
 Z_i\colon\quad 1-w_i^2=z_i^{m_i}u_i^{m_i-2},\quad w_i\ne0.
$$

The group $\quot{G}{H}\simeq(\ZZ/2\ZZ)^2$ acts on $Z_1\times Z_2$ by the rule
$$
 (u_i,z_i,w_i)\longmapsto
 (\varepsilon u_i,\varepsilon z_i,\varepsilon\eta w_i),
 \qquad \varepsilon,\eta\in\{1,-1\},
$$
with the same signs on both factors. Now put $Z:=\quot{(Z_1\times Z_2)}{(\ZZ/2\ZZ)^2}$. Then $Z$ is normal and $U$ is
the image of the open subset $u_1u_2\neq 0$.

The image of $u_i=0$ in $Z$ is irreducible. Indeed, if $m_i>2$,
the two components $w_i=\pm1$ are interchanged by $(\ZZ/2\ZZ)^2$. For $m_i=2$
we get the irreducible curve $w_i^2+z_i^2=1$.

Extend the valuation of $E_{i,1}$ to $\CC(V)$ by assigning weights
$\frac{1}{m_i},$ $1-\frac{1}{m_i}$ to $x_i,$ $y_i$ and zero to the other variables.
Then $u_i$ has order one and $z_i,$ $w_i$ have order zero.
The residue of $z_i$ is represented by
$$
 \frac{2y_i}{x_i^{m_i-1}}\quad(m_i>2),\quad
 \frac{2x_iy_i}{x_i^2+y_i^2}\quad(m_i=2).
$$

Thus for $j\ne i$ the functions $z_i^2,$ $a_j,$ $b_j$ have algebraically
independent residues. It follows that the centre of the valuation of
$E_{i,1}$ is the generic point of the image of $u_i=0$. Moreover,
$\ord_{E_{i,1}}(a_i)=1$. By~\eqref{wzor} we get $Y_0\simeq Z$.

The stabilizer of $P=((0,0,1),(0,0,1))\in Z_1\times Z_2$ is
$\{(1,1),(-1,-1)\}$. In the local parameters $u_1,z_1,u_2,z_2$ at $P$
the element $(-1,-1)$ acts as $-\mathrm{Id}$.
\end{proof}

By Lemmas~\ref{dhz:reflections} and~\ref{dhz:rotations} the open subset $Y_0$ of $Y$ is singular, a contradiction.
This proves Theorem~\ref{main}.

To prove Corollary~\ref{main2} take $m_1=m$, $m_2=2$, where $m\geq 3$ is odd. Then $(h_1,h_2)$ has
order $4m$ and hence generates $D$. Therefore $G$ is dihedral of order $8m$.

For $n\geq 4$ let $G$ act trivially on the last $n-4$ coordinates.
Then
$$
 \quot{\CC^n}{G}\simeq X_{m,2}\times\mathbb A^{n-4}.
$$
This is a minimally embedded complete intersection of codimension two.

By generic smoothness and adjunction, a projective crepant resolution would induce a projective crepant
resolution of $X_{m,2}$ over a general point of $\mathbb A^{n-4}$, contrary to Theorem~\ref{main}.

Let $B_\varepsilon$ be a small $G$-invariant ball around the origin.
By the Chevalley--Shephard--Todd theorem the inverse image of the
smooth locus of $\quot{B_\varepsilon}{G}$ is
$$
 B_\varepsilon\setminus\bigcup_{1\ne g\in G}\Fix(g).
$$
This set is simply connected, since each fixed space has real
codimension at least four. Thus the local fundamental group of the
smooth locus is isomorphic to $G$.

Since $|G|=8m$, the germs are pairwise analytically non-isomorphic.

\enlargethispage{2\baselineskip}
\setlength{\bibitemsep}{0pt}
\renewcommand*{\bibfont}{\fontsize{10}{11}\selectfont}
\printbibliography[heading=bibintoc,title={References}]
\end{document}